\documentclass[11pt,a4paper]{article}
\usepackage[T1]{fontenc}
\usepackage{amsmath,amssymb,amsthm,geometry,booktabs,microtype,hyperref}
\hypersetup{hidelinks}
\newtheorem{theorem}{Theorem}
\newtheorem{lemma}[theorem]{Lemma}

\newtheorem{corollary}[theorem]{Corollary}
\theoremstyle{remark}\newtheorem{remark}[theorem]{Remark}
\newcommand{\RR}{\mathbb R}
\newcommand{\CC}{\mathbb C}
\newcommand{\ZZ}{\mathbb Z}
\newcommand{\SL}{\widetilde{\mathrm{SL}_2(\RR)}}

\newcommand{\Spec}{\operatorname{Spec}}
\title{First Eigenfunctions and Horizontal Heegaard Splittings of Brieskorn Homology Spheres}
\author{Carlos A. Cadavid\textsuperscript{1,*} and Juan D. V\'elez\textsuperscript{2}\\[0.65em]
\small \textsuperscript{1}Departamento de Matem\'aticas, Universidad EAFIT, Medell\'in 050022, Colombia\\
\small \textsuperscript{2}Departamento de Matem\'aticas, Universidad Nacional de Colombia, Bogot\'a 111321, Colombia\\[0.2em]
\small \textsuperscript{*}Corresponding author: \href{mailto:ccadavid@eafit.edu.co}{ccadavid@eafit.edu.co}\\
\small Juan D. V\'elez: \href{mailto:jdvelez@unal.edu.co}{jdvelez@unal.edu.co}}
\hypersetup{pdfauthor={Carlos A. Cadavid and Juan D. V\'elez},pdftitle={First Eigenfunctions and Horizontal Heegaard Splittings of Brieskorn Homology Spheres}}
\date{}
\begin{document}
\maketitle
\begin{abstract}
We determine the first positive eigenvalue and eigenspace of the Laplace--Beltrami operator on the Brieskorn integral homology spheres $\Sigma(p,q,r)$ with hyperbolic base orbifold $S^2(p,q,r)$, where $2\le p<q<r$ are pairwise coprime. We use a fixed curvature-normalized locally homogeneous $\SL$ metric. Put $D=pqr-pq-pr-qr$ and $h=pq/D$. The first positive eigenvalue is $h+h^2$, and its real eigenspace is two-dimensional, spanned by the real and imaginary parts of a holomorphic mode of Seifert weight $pq$. The spectral proof is analytic for $r\ge200$ and computer-assisted for $r<200$, using arithmetic exclusions and polynomial positivity certificates rather than discretized eigenvalue problems. Every nonzero real first eigenfunction is an index-ordered Morse function, with signature $(2,q,q,2)$ for $p=2$ and $(p+q,pq,pq,p+q)$ otherwise. Its nodal set is the horizontal Heegaard surface at the exceptional fiber of order $r$, of genus $(p-1)(q-1)$; the minimum Heegaard genus is two. The splitting is strongly irreducible when $r>pq$. Consequently, for an open dense set of real $L^2$ initial data, the mean level of the heat evolution eventually realizes this splitting. In particular, heat flow on the fixed model geometry selects strongly irreducible Heegaard surfaces of unbounded genus on genus-two homology spheres. This last conclusion requires no finite computation.
\end{abstract}

\section{Introduction}
For a closed connected Riemannian manifold $(M,g)$, the first positive eigenspace of the Laplace--Beltrami operator governs the long-time behavior of the heat equation modulo constants. It is natural to ask to what extent the low-energy functions selected by this process reflect the topology of $M$. In dimension three, two distinct measures of topological complexity are the minimum number of critical points of a Morse function and the minimum genus of a Heegaard splitting. Neither is a variational constraint in the Rayleigh characterization of the first eigenvalue.

There is considerable flexibility in nodal topology if one is allowed to change the metric. Enciso and Peralta-Salas \cite{EPS} showed that a prescribed separating hypersurface can be realized, up to diffeomorphism, as the first nodal set for a suitable metric; Enciso, Peralta-Salas and Steinerberger \cite{EPSS} obtained a corresponding realization within a fixed conformal class. The question considered here is different: we fix a locally homogeneous metric, do not prescribe a splitting in the variational problem, and determine which topology is selected by the first eigenspace. The contribution is thus not the existence of first eigenfunctions with complicated nodal sets for some metric, but their explicit identification for a geometrically specified metric. Related realization results for complex first eigenfunctions and knotted zero sets appear in \cite{EHPS}.

For the complementary inverse-spectral question of how the Laplace spectrum determines the local geometry of compact locally homogeneous three-manifolds, see Lin, Schmidt and Sutton \cite{LSS}. Our question concerns the topology of individual low-energy eigenfunctions rather than heat-trace invariants.

The spectral geometry of circle bundles provides a second, particularly close context. Jung and Zelditch \cite{JZ20,JZ21,JZ24} study equivariant eigenfunctions of connection metrics, proving nodal connectivity results for generic metrics and analyzing the genus of random equivariant spherical harmonics. Cianci, Judge, Lin and Sutton \cite{CJLS} develop generic spectral multiplicity and nodal-domain results for torus-invariant metrics. In contrast, our Seifert action is locally free but not free, the metric is fixed, and the relevant equivariance weight is determined by a comparison across all Fourier sectors. Having two nodal domains alone does not identify them as handlebodies; here the phase map identifies a particular horizontal Heegaard splitting and the amplitude determines the complete Morse signature.

Our examples are the Brieskorn integral homology spheres with hyperbolic base orbifold. These manifolds have Heegaard genus two, but admit horizontal splittings of much larger genus. The family $\Sigma(p,q,npq-1)$, obtained by reciprocal integral surgery on torus knots up to orientation \cite{Moser}, is a particularly useful source. The topology and irreducibility of the horizontal splittings are classical \cite{Sedgwick,Schultens}. We identify the eigenmode whose phase gives the horizontal open book at the exceptional fiber of largest order, prove that it is selected by the heat equation, and determine all its critical points. The results are not limited to the surgery family. The link description as a quotient of the universal covering group and its automorphic generators are classical, going back to Milnor and Dolgachev \cite{Milnor75,Dolgachev75}. See also Tsanov \cite{Tsanov} for related automorphic constructions. In particular, we do not claim novelty for the existence of the holomorphic generator of weight $pq$. The new spectral question is whether its realification exhausts the first positive eigenspace of the specified Riemannian metric.

The proof combines the Fourier decomposition along the Seifert fibers with magnetic energy bounds on a hyperbolic triangle orbifold. Holomorphic sections give a candidate eigenmode, but do not by themselves establish that it is the first one. To rule out competing weights we combine a scalar isoperimetric estimate, local angular-energy inequalities at cone points and global control of the mass of a section. A uniform analytic estimate treats the infinite range $r\ge200$; exact rational and interval calculations handle the remaining cases. Independently of the spectral comparison, the modulus of the candidate mode can be recovered from the hyperbolic density. A maximum principle and a Riccati equation then determine its critical points. This separates the analytic problem of spectral selection from the differential-topological problem of identifying the selected structure.

The resulting first eigenfunctions are never Morse-minimal, even in the cases in which the selected Heegaard genus is minimal. Moreover, in a family of genus-two manifolds the selected strongly irreducible Heegaard genus tends to infinity. Thus the three quantities---Rayleigh quotient, Morse complexity, and Heegaard genus---need not be minimized together, even for a fixed Thurston model geometry.

\subsection{Main statements}
Let $2\le p<q<r$ be pairwise coprime integers and set
\[
\delta=1-\frac1p-\frac1q-\frac1r>0,\qquad D=pqr\delta,\qquad h=\frac{pq}{D}=\frac1{r\delta}.
\]
Let $M=\Sigma(p,q,r)$ carry the connection metric specified in Section~\ref{sec:geometry}: the base has curvature $-1$, the unit vertical field has dual one-form $\eta$, and $d\eta=\pi^*\omega_B$ after the indicated orientation choices. This fixes the vertical scale, not merely the Thurston geometry. Write $L=-\Delta\ge0$. For a Morse function we call $(c_0,c_1,c_2,c_3)$ its signature, where $c_i$ is the number of critical points of index $i$; it is \emph{ordered by index} if every critical value of index $i$ is strictly less than every critical value of index $j>i$. We use \emph{Morse-minimal} to mean minimal total critical-point count among all Morse functions on the manifold.

Write $\Psi$ for the nonzero holomorphic weight-$pq$ mode constructed in Section~\ref{sec:geometry}, unique up to complex scaling. Our first two theorems determine the spectral position of this mode.

\begin{theorem}[Spectral dominance in the analytic range]\label{thm:analytic}
If $r\ge200$, the first positive eigenvalue is $h+h^2$, and its real eigenspace is $\operatorname{span}_{\RR}\{\Re\Psi,\Im\Psi\}$.
\end{theorem}

\begin{theorem}[Finite-range spectral dominance, computer-assisted]\label{thm:finite}
If $r<200$, the first positive eigenvalue is $h+h^2$, with real eigenspace $\operatorname{span}_{\RR}\{\Re\Psi,\Im\Psi\}$. The proof uses the finite rational and outward-rounded interval verifications described in Section~\ref{sec:finite}.
\end{theorem}
\begin{theorem}[Distinguished eigenmode and its topology]\label{thm:mode}
There is a complex eigenfunction $\Psi$ of Seifert weight $pq$, unique up to a complex scalar among the holomorphic modes of that weight, with eigenvalue $h+h^2$. Every $f=\Re(c\Psi)$, $c\in\CC\setminus\{0\}$, is a Morse function ordered by index, with signature
\[
(c_0,c_1,c_2,c_3)=
\begin{cases}(2,q,q,2),&p=2,\\(p+q,pq,pq,p+q),&p\ge3.\end{cases}
\]
The surface $f^{-1}(0)$ is a horizontal Heegaard splitting of genus $(p-1)(q-1)$. It is strongly irreducible if $r>pq$ and stabilized if $r<pq$. The minimal Heegaard genus of $M$ is two; $f$ is never Morse-minimal.
\end{theorem}

Theorems~\ref{thm:analytic} and \ref{thm:finite} together identify the first eigenspace. Theorem~\ref{thm:mode} concerns the distinguished mode at every triple, independently of its spectral position. We state the analytic and computer-assisted ranges separately so that their proof dependencies are explicit.

\begin{corollary}[Heat selection]\label{cor:heat}
For every triple as above, the complement of the kernel of $P_{E_1}$ is an open dense subset of $L^2(M;\RR)$. For each initial datum in this subset, there exists $T<\infty$ such that, for all $t>T$, the heat evolution has the Morse signature and index ordering of Theorem~\ref{thm:mode}. Its mean level is a regular Heegaard surface isotopic to the horizontal splitting at $K_r$. For $r\ge200$ this corollary is entirely analytic.
\end{corollary}

\begin{corollary}[Unbounded excess of nodal genus]\label{cor:unbounded}
For odd $q\ge51$, the fixed curvature-normalized connection metric on $M_q=\Sigma(2,q,4q-1)$ has the following property. For an open dense set of real $L^2$ initial data, at all sufficiently large times the heat evolution is an index-ordered Morse function with signature $(2,q,q,2)$, and its mean level is a strongly irreducible Heegaard surface of genus $q-1$. In contrast, $g_H(M_q)=2$, and the minimum Morse signature is $(1,2,2,1)$. Thus the ratio of the selected Heegaard genus to the minimum genus is unbounded.
\end{corollary}
The finite-range theorem extends this conclusion to every odd $q\ge5$. The unbounded-genus conclusion already follows in the analytic range.

\section{Geometric normalization and magnetic decomposition}\label{sec:geometry}
The Brieskorn sphere \cite{Milnor} is the link
\[
M=\{z_1^p+z_2^q+z_3^r=0\}\cap S^5\subset\CC^3.
\]
The Seifert action is
\[
R_\theta(z_1,z_2,z_3)=(e^{iqr\theta}z_1,e^{ipr\theta}z_2,e^{ipq\theta}z_3).
\]
Its base is the triangle orbifold $B=S^2(p,q,r)$ and its exceptional fibers $K_p,K_q,K_r$ are the respective coordinate-zero circles. Give $B$ its curvature $-1$ metric, of area $2\pi\delta$. The absolute rational Euler number of the fibration is $1/(pqr)$, since $M$ is an integral homology sphere and its three multiplicities are pairwise coprime (the order of the abelianization is $pqr|e|$). Choose the sign convention for the circle bundle so that its positive-weight line bundles have positive degree. Let $\eta$ be a connection one-form whose curvature is $\pi^*\omega_B$ and whose integral along an oriented regular fiber is $\ell$. Indeed, starting with a connection on the circle orbibundle, one can prescribe its curvature in the given real cohomology class by adding a basic one-form. The normalized Chern--Weil identity is
\[
\frac1\ell\int_B\omega_B=\frac1{pqr},\qquad \ell=2\pi pqr\delta=2\pi D.
\]
Thus $t$ below is a local arclength coordinate, of period $\ell$ along a regular fiber, rather than the original angle $\theta$ of period $2\pi$. The connection metric is
\[
g=\pi^*g_B+\eta^2.
\]
Its lift to the universal cover is the fixed homogeneous $\SL$ model with curvature and vertical normalization as above: on $\mathbb H^2$ two connection potentials with the same curvature differ by an exact form. This specifies precisely the metric, independently of conventions for the term ``Sasaki metric.'' The metric is not the one induced by the Euclidean embedding in $\CC^3$.

Decompose complex $L^2(M)$ into the Fourier sectors $\mathcal H_m$, $m\in\ZZ$, on which $R_\theta^*$ acts by $e^{im\theta}$. Writing $f=u e^{ikt}$ in a local fiber arclength coordinate, where $k=m/D$, and $\eta=dt+A$, yields
\[
 L_m=H_k+k^2,\qquad H_k=(d-ikA)^*(d-ikA),\qquad dA=\omega_B.
\]
The weight-zero operator is the scalar Laplacian on $B$. Complex conjugation exchanges weights $m$ and $-m$. For $m>0$, Bochner--Kodaira gives
\begin{equation}\label{eq:bochner}
H_k=2\bar\partial_k^*\bar\partial_k+k.
\end{equation}
The associated orbifold line bundle $\mathcal L_m$ has curvature $-ik\omega_B$, hence degree $(k/2\pi)\operatorname{area}(B)=m/(pqr)$. At a vertex of order $a$, where $\{a,b,c\}=\{p,q,r\}$, the angular character is the residue $j_a\in\{0,\ldots,a-1\}$ satisfying $bcj_a\equiv m\pmod a$. Its desingularized degree is
\[
d_m=\frac m{pqr}-\sum_{a=p,q,r}\frac{j_a}{a}.
\]
Indeed, the local invariant holomorphic expressions have the form $\zeta^{j_a}F(\zeta^a)$, and removing these forced orders of vanishing produces an ordinary line bundle on $\mathbb{CP}^1$ of degree $d_m$. Its dimension of holomorphic sections is $\max(0,d_m+1)$. In particular, if $0<m<pq$, at least one $j_a$ is nonzero (otherwise $pqr$ divides $m$). Consequently $\sum_a j_a/a\ge 1/r>m/(pqr)$, so $d_m<0$ and there are no holomorphic sections in any of these positive weights.

For $m=pq$, the characters are $(0,0,1)$ and $d_m=0$. Thus a unique complex line of holomorphic sections exists. Its generator $\Psi$ has a simple transverse zero along $K_r$ (in the uniformizing chart of the total space), no other zeros, and by \eqref{eq:bochner} eigenvalue $h+h^2$. For $m>pq$, the lower bound $k+k^2$ is strictly greater. Equality at $m=pq$ occurs precisely in the distinguished holomorphic line. It remains to exclude $0\le m<pq$ (omitting constants).

\begin{remark}
The weighted coordinate $z_3$ on the algebraic link has the same character and zero fiber as $\Psi$. The holomorphic section here is evaluated on the unit circle bundle for the chosen connection metric. No claim is made that the unrescaled Euclidean coordinate $z_3$ on the ordinary unit link is literally a Laplace eigenfunction. The distinction is essential when computing amplitudes and critical points.
\end{remark}

\subsection{Ladder operators and the Casimir}\label{sec:casimir}
The magnetic factorization and the associated raising and lowering operators belong to the classical hyperbolic Landau-level framework (see Comtet \cite{Comtet} and the modern discussion for closed hyperbolic surfaces in \cite{CL}). For spectral-gap bounds and numerical spectral information on hyperbolic orbifolds, see Kravchuk, Maz\'a\v c and Pal \cite{KMP}; related scalar and spin spectral-gap bounds appear in \cite{GPSX}. For a recent sub-Riemannian trace formula on compact quotients of $\mathrm{SL}_2(\RR)$ with torsion-free base group, see Baudoin \cite{Baudoin26}; the operator there is the horizontal sub-Laplacian, not the full Riemannian operator used here. Those settings do not by themselves settle the competition among all fractional weights of the Brieskorn Seifert action. Here we use a local calculation and its global line-bundle interpretation.
In upper-half-plane coordinates take $\eta=dt+dx/y$, with orthonormal frame $X=y\partial_x-\partial_t$, $Y=y\partial_y$, $Z=\partial_t$. Put
\[
T_-=e^{-it}(X+iY),\qquad T_+=e^{it}(X-iY).
\]
Using $[X,Y]=-X-Z$, one finds $[Z,T_\pm]=\pm iT_\pm$ and $[T_-,T_+]=2iZ$. Both operators have zero divergence relative to $y^{-2}dx\,dy\,dt$. Writing $T_-=E_1+iE_2$ gives $[E_1,E_2]=-Z$, $[Z,E_1]=E_2$ and $[Z,E_2]=-E_1$. Thus $\mathcal C=-E_1^2-E_2^2+Z^2$ commutes with these operators and is $H_k-k^2$ in weight $m$.

\begin{lemma}[Global weight shift]\label{lem:weightshift}
The local operators $T_-$ and $T_+$ define mutually negative adjoints between the global weight spaces, shifting the integer Seifert weight by $-D$ and $D$, respectively. For an eigenfunction of positive weight, $T_-f=0$ if and only if the associated section is holomorphic.
\end{lemma}
\begin{proof}
The operators globalize because $\mathcal L_D\simeq K_B$, the orbifold canonical bundle: their orbifold degrees are $\delta$ and their local characters are $a-1$, as $D\equiv-bc\pmod a$. These data determine the holomorphic orbifold line bundle over the sphere. The unitary connections agree up to gauge. Indeed their curvature forms agree, and their quotient is a flat unitary orbifold line bundle. Every flat character of the triangle group is trivial: in its abelianization the three generators have orders dividing $p,q,r$ and sum to zero. Multiplication by $qr$, $pr$ and $pq$, respectively, kills the other two generators and is invertible on the cyclic group generated by the remaining one. Hence all three vanish. The unitary canonical frame is proportional to $y\,dz$, with connection $d-i\,dx/y$. In this identification $T_-$ acts by the antiholomorphic derivative, with $\overline K_B\simeq K_B^{-1}$. Therefore it maps $\mathcal H_m$ to $\mathcal H_{m-D}$, and $T_+$ is its conjugate. Integration by parts gives $T_-^*=-T_+$ and $-T_+T_-=H_k-k$ in weight $m$. For positive $m$ its kernel is precisely the holomorphic line-bundle sections. In a local unitary trivialization, $T_-f=e^{i(k-1)t}(\nabla_X+i\nabla_Y)u$, where the horizontal covariant derivatives are $y\partial_x-ik$ and $y\partial_y$. The complex frame factor represents the canonical inverse bundle under the above identification. This also shows directly why the local formulas respect the transition functions, including those of the uniformizing charts. All identities may be applied to smooth eigenfunctions, so no extension of the unbounded operators is needed.
\end{proof}

For clarity, in weight $m$ the two local products are
\[
-T_+T_-=H_k-k,\qquad -T_-T_+=H_k+k.
\]
Indeed, $T_+T_-=X^2+Y^2-Y-iZ$ and $T_-T_+=X^2+Y^2-Y+iZ$, while the horizontal Laplacian is $-X^2-Y^2+Y$ on that weight. Applying $-T_-T_+$ in weight $m-D$ to $T_-f$ gives $T_-(-T_+T_-f)$, hence its horizontal eigenvalue is $\lambda-k^2-k-(k-1)$. Adding the vertical eigenvalue $(k-1)^2$ proves directly that if $Lf=\lambda f$ and $T_-f\ne0$, then
\begin{equation}\label{eq:casimir}
 L(T_-f)=(\lambda+2(k-1)^2-2k^2)T_-f.
\end{equation}
A nonzero descent into weight zero is orthogonal to constants, since $T_+$ annihilates constants.

\section{A lower bound for the basic spectral gap}
\begin{lemma}\label{lem:iso}
For $0<s\le\pi\delta$, the isoperimetric profile of $B$ satisfies $I(s)^2\ge s^2+4\pi s/r$.
\end{lemma}
\begin{proof}
For each smooth simple closed boundary curve avoiding the cone points, one of its two disks contains at most one cone point, of order $a\le r$ (take $a=1$ if there is none). The disk with at most one cone point has orbifold fundamental group trivial or cyclic of order $a$, and its inclusion into the triangle orbifold is injective on this group (a vertex rotation has order exactly $a$ in the hyperbolic triangle group). A component of its preimage in the universal orbifold cover $\mathbb H^2$ is consequently a smooth disk, mapping with orbifold degree $a$. It has area $aA$ and boundary length $aL$. The hyperbolic isoperimetric inequality on that disk gives $L^2\ge A^2+4\pi A/a$. For a boundary with several components choose such a disk for each curve. Their symmetric difference equals one side of the boundary, up to complement, and hence the sum of their areas is at least the smaller region's area. The inequality $\sum_i\sqrt{A_i^2+cA_i}\ge\sqrt{(\sum_i A_i)^2+c\sum_i A_i}$ gives the claim. Approximation handles admissible boundaries through cone points.
\end{proof}
\begin{lemma}\label{lem:poincare}
The first positive scalar eigenvalue on $B$ satisfies
\[\Lambda_B\ge c_0:=\frac14+\frac{23}{4}h>\frac14+5h.\]
\end{lemma}
\begin{proof}
Take a nodal domain of a first eigenfunction with area $S\le\pi\delta$. Coarea, Cauchy--Schwarz and decreasing rearrangement, followed by scaling area to $y\in[0,1]$, give
\[
\Lambda_B\ge\inf_{v(1)=0}\frac{\int_0^1(y^2+4hy)|v'|^2dy}{\int_0^1|v|^2dy}.
\]
Hardy's inequality bounds the $y^2$ contribution below by $1/4$. For the $y$ contribution set $b=23/16$, $P(y)=\sum_{j=0}^5(-b)^j y^j/(j!)^2$ and $\phi(y)=P(y)-P(1)$. The Bernstein coefficients of $P'$ are negative and $P(1)=17997619/5033164800>0$. Thus $\phi>0$ on $[0,1)$, $\phi(1)=0$ and
\[-(y\phi')'-b\phi=bP(1)-b(-b)^5y^5/(5!)^2>0.\]
The positive-function transform gives $\int y|v'|^2\ge b\int |v|^2$, initially for smooth functions and then by density in the form domain. Adding the bounds proves the result.
\end{proof}
Except for $(2,3,7)$, one has $h\le6/5$ (use $r\ge11$ for $(2,3)$, $h\le10/11$ for $p=2,q\ge5$, and $h\le12/13$ for $p\ge3$). Hence $c_0>h+h^2$, excluding the basic sector except for that special triple.

\section{Local magnetic estimates and global mass control}\label{sec:estimates}
Let $1\le m<pq$, $k=m/D$ and $E_0=h+h^2-k^2$. Consider an embedded cone disk of order $a$ with radius $R$ and set $x=\cosh s-1$, $X=\cosh R-1$, $P=x(x+2)$. Its area fraction is $\theta=X/(a\delta)$. In radial gauge $A=x\,d\varphi$ the energy of an allowed angular mode $j$ (suppressing the common angular factor) is
\[
Q_j(v)=\int_0^X\left(P|v'|^2+\frac{(j-kx)^2}{P}|v|^2\right)dx.
\]
For $j\ne0$, regularity imposes vanishing at the cone vertex. For a real auxiliary function $g$ with $g(X)=0$ we expand the nonnegative integral $\int_0^X P|v'-gv/P|^2dx$. The boundary term $[g|v|^2]_0^X$ vanishes: at $X$ by the imposed condition, and at zero because the angular character is nontrivial. Integration by parts gives
\[
Q_j(v)\ge\int_0^X\left(-g'+\frac{(j-kx)^2-g^2}{P}\right)|v|^2dx.
\]
Taking $g=|j|(1-x/X)$ with $kX\le1$ proves $Q_j\ge |j|\|v\|^2/X$. The second term is nonnegative and decreasing, since after cancellation of $x$ its numerator is $2j^2/X-2jk+(k^2-j^2/X^2)x$. Evaluating at $X$ yields the stronger bound
\begin{equation}\label{eq:local}
c(j,k,X)=\frac{|j|}{X}+\frac{(j-kX)^2}{X(X+2)}.
\end{equation}
For a nontrivial character $j_a$, the possible angular integers are $j_a+a\ZZ$. Since $0\le kx\le kX\le1$, the potential of every positive representative is at least that of $j_a$, and the potential of every negative representative is at least that of $j_a-a$. Thus the infimum is bounded below by the smaller of the two bounds for these representatives. The cone factor in the radial measure is common to the energy and the norm and cancels. For sharper bounds take $g=|j|(1-x/X)(1+s x/X)$ for rational $s$ and verify the resulting polynomial inequality in Bernstein form.

Normalize base area to one and $\|u\|_2=1$. If $E$ is horizontal energy, diamagnetism and Lemma~\ref{lem:poincare} give $v=\operatorname{Var}(|u|)\le E/c_0$. Decomposing $|u|$ into a constant and a mean-zero function, and using Cauchy--Schwarz on a region $U$ of area fraction $\theta$, gives
\begin{equation}\label{eq:mass}
\|u\|_U^2\ge\theta\left[\sqrt{1-v}-\sqrt{(1-\theta)v/\theta}\right]_+^2.
\end{equation}
For disjoint disks with bounds $c_a$, let $C=c_a$ on each disk and zero elsewhere. Then $\int C|u|^2\le E$ and, for $t>0$, weighted Cauchy--Schwarz gives
\begin{equation}\label{eq:global}
1-E/c_0\le(E+t)\left(\frac{1-\sum_a\theta_a}{t}+\sum_a\frac{\theta_a}{c_a+t}\right).
\end{equation}
The left-hand side decreases and the right-hand side increases with $E$. A strict violation at $E=E_0$ therefore excludes the entire sector at or below the candidate eigenvalue. This remains true using any verified lower bound for $\Lambda_B$ in place of $c_0$. Similarly, in \eqref{eq:mass} one may replace $v$ by an upper bound and $\theta$ by a lower bound: the square-bracket mass estimate is decreasing in $v$ and increasing in $\theta$ after multiplication by $\theta$.

To certify embeddedness and disjointness, put $A_a=\pi/a$. The distance $d_a$ to the opposite geodesic and vertex distance $d_{ab}$ satisfy
\[
\cosh^2d_a=\cos^2A_b+\frac{(\cos A_c+\cos A_a\cos A_b)^2}{\sin^2 A_a},\quad
\cosh d_{ab}=\frac{\cos A_c+\cos A_a\cos A_b}{\sin A_a\sin A_b}.
\]
The conditions $R_a<d_a$ and $R_a+R_b<d_{ab}$ suffice in the doubled triangle. All these comparisons admit rational certificates.

\section{Analytic exclusion for large triples}\label{sec:tail}
\begin{proof}[Proof of Theorem~\ref{thm:analytic}]
By the preceding bounds only $1\le m<pq$ need be excluded. Such a weight has nontrivial characters at at least two vertices, since it cannot be divisible by the product of any two of $p,q,r$. Assume $r\ge200$ and $E\le h+h^2$. From Lemma~\ref{lem:poincare},
\[
v\le\frac{1+h}{r\delta/4+5},\qquad h\le\frac6{r-6}<1/32,\qquad v<0.08.
\]
In all three cases below $kX_i\le h r/8=1/(8\delta)<1$, since $\delta\ge1/6-1/200$. For the estimates on altitudes we may interchange the labels of the other two vertices: the displayed altitude formula is symmetric in them. In Case C at least one of those other orders is at least $32$, so its cosine exceeds $0.99$.

\emph{Case A.} A nontrivial character at order $a\le5$. Choose $X=a/32$. For $a=2$, the altitude formula gives $\cosh^2d_a>1.23>(1+2/32)^2$; for $3\le a\le5$, $\cosh d_a\ge0.99/\sin(\pi/a)>1+a/32$. Thus the disk is embedded and $kX\le1$. Its area fraction is $1/(32\delta)$ and $v/\theta<0.60$. Equation~\eqref{eq:mass} gives $\|u\|_U^2/\theta>(0.95-0.78)^2=0.0289$. The bound $1/X$ implies $E>0.0289(r/a)h\ge1.156h>h+h^2$.

\emph{Case B.} A nontrivial character at $6\le a\le31$. Take $X=a/8$, embedded since $\cosh d_a\ge0.99a/\pi>1+a/8$. Again $kX\le1$. Now $v/\theta<0.15$, whence $\|u\|_U^2/\theta>0.3136$ and $E>0.3136(200/31)h>h+h^2$.

\emph{Case C.} Two nontrivial characters have orders $a,b\ge32$. Use $X_i=i/8$. Both disks are embedded by the altitude bound and disjoint because
\[
\cosh(R_a+R_b)\le2(1+a/8)(1+b/8)\le50ab/1024<ab/(2\pi^2)\le\cosh d_{ab}.
\]
Here $q\ge32$, $\delta>1/2-1/32-1/200$, and $h<1/92$. Thus $v<0.04$. Their union has fraction $\theta=1/(4\delta)$; moreover $(4\delta-1)v\le(1+1/92)3/55<0.0576$, by monotonicity of $(4\delta-1)/(50\delta+5)$ on $\delta\le1$. Applying \eqref{eq:mass} gives $\|u\|_U^2/\theta>(0.97-0.24)^2=0.5329$. Since $kX_i\le1$ and $a,b\le r$, $E>(8/r)\theta\,0.5329=1.0658h>h+h^2$. All cases contradict the assumption.
\end{proof}

\section{The Morse structure of the distinguished mode}\label{sec:morse}
This section is independent of the finite spectral verification. Let $A_*=|\Psi|$, and locate the base vertices at $z=0,1,\infty$. Put $\alpha=1/p$, $\beta=1/q$, $\gamma=1/r$, $a=1-\alpha$, $b=1-\beta$. Write the hyperbolic density as $\rho=e^v$ and define
\[
 W=v+a\log|z|+b\log|z-1|.
\]
Liouville's equation gives $\Delta_{\RR^2}W=\rho^2$ off the vertices. The line-bundle curvature gives $\Delta_B\log A_*=-h$ off its simple zero at $K_r$. The function $\log A_*+hW$ is harmonic and bounded at all three vertices: at infinity $W=\delta\log|z|+O(1)$ and $\log A_*=-(1/r)\log|z|+O(1)$. It is therefore constant on the sphere, and
\begin{equation}\label{eq:amp}
A_*=C e^{-hW}.
\end{equation}
We will determine the critical points of $W$ on the complement of the zero and interpret them in uniformizing charts at cone points.

\subsection{Exclusion of nonreal critical points}
Set $s=(1-\alpha-\beta-\gamma)/2$, $t=(1-\alpha-\beta+\gamma)/2$, and
\[
F(z)={}_2F_1(s,t;1-\alpha;z),\qquad G_0(z)={}_2F_1(s+\alpha,t+\alpha;1+\alpha;z).
\]
The local developing map of Kraus, Roth and Sugawa \cite[Lemmas 4.1--4.2]{KRS} is $d(z)=C_0z^\alpha G_0(z)/F(z)$. The Wronskian of the hypergeometric equation gives $d'(z)=C_0\alpha z^{\alpha-1}(1-z)^{-b}/F(z)^2$. Hence
\[
W=P_0(z)-\log(1-C_0^2|z|^{2\alpha}Q_0(z)),
\]
where $P_0=\log(2C_0\alpha)-2\log|F|$, $Q_0=|G_0/F|^2$ are real analytic near zero and invariant under conjugation, with $Q_0(0)=1$. Their $y$ derivatives are $O(y)$. In particular, uniformly in the upper half-plane near zero,
\[
W_y=2\alpha C_0^2 y|z|^{2\alpha-2}(1+o(1))>0.
\]
The corresponding expansion at one gives the same sign. At infinity the developing-map expansion in the coordinate $w=1/z$ has a logarithmic leading term and a remainder of order $|w|^{2\gamma}$ plus a real-analytic term vanishing at $w=0$; differentiation gives $W_y=O(1/|z|)$ uniformly on the upper semicircle. Differentiating Liouville yields
\[
(\Delta_{\RR^2}-2\rho^2)W_y=-2y\rho^2\left(\frac a{|z|^2}+\frac b{|z-1|^2}\right)<0\quad(y>0).
\]
To justify the unbounded-domain argument, remove small semicircles at $0,1$ and truncate by a large upper semicircle. The inner boundaries have nonnegative $W_y$, and on the real intervals $W_y=0$. The negative part of the outer boundary values tends uniformly to zero. A negative interior minimum of $W_y$ below all boundary values would contradict the displayed differential inequality. Passing to the limit proves $W_y\ge0$; the strict right-hand side then rules out an interior zero. Reflection gives the opposite sign below. Hopf's lemma gives $W_{yy}(x,0)>0$ for $x\ne0,1$. Thus all regular critical points are real.

\subsection{The exceptional fibers}
If $p\ge3$, rotation symmetry in the uniformizing charts at $0,1$ forces the Hessian of $\log A_*$ to be a scalar matrix; its trace is $-h$. Both vertices are nondegenerate maxima. If $p=2$, the expansion above gives
\[
W(z)=W(0)+C_0^2|z|-4st\Re z+O(|z|^2).
\]
In the chart $z=\zeta^2$ the quadratic part is $(C_0^2-4st)\xi^2+(C_0^2+4st)\eta^2$. In the formula of \cite[Lemma 4.2]{KRS}, the three hypergeometric parameters are $(s,t,1-\alpha)$ in our notation. When $\alpha=1/2$, using $\Gamma(3/2)=\Gamma(1/2)/2$ and $\Gamma(1+x)=x\Gamma(x)$, the developing-map constant gives
\[
\frac{C_0^2}{4st}=R(s)R(t),\qquad R(x)=\frac{\Gamma(1-x)\Gamma(1/2+x)}{\Gamma(1/2-x)\Gamma(1+x)}<1.
\]
Indeed $R(x)=G(1/2-x)/G(1/2+x)$, where $G(y)=\Gamma(y+1/2)/\Gamma(y)$ is strictly increasing by strict log-convexity of the gamma function. Thus the order-two vertex is a nondegenerate saddle, and the order-$q$ vertex remains a maximum. The zero at $K_r$ is simple transversely and must be treated as a zero of the complex section, not as a smooth positive critical point of its modulus.

\subsection{Critical points on the real segment}
The Schwarzian of the hyperbolic density \cite[Eq.~(4.2)]{KRS} is
\[
S_\rho(z)=\frac12\left(\frac{1-\alpha^2}{z^2}+\frac{1-\beta^2}{(1-z)^2}+\frac{1-\alpha^2-\beta^2+\gamma^2}{z(1-z)}\right).
\]
On the real axis $v_y=0$ and $S_\rho=v_{xx}-\rho^2/2-v_x^2/2$. Write $V=W_x(x,0)$ and $J=2st$. Substitution gives
\begin{equation}\label{eq:riccati}
V'=\frac{V^2}{2}-\left(\frac ax+\frac b{x-1}\right)V+\frac{\rho^2}{2}+\frac{J}{x(x-1)}.
\end{equation}
To check the constant term in this substitution, the coefficients of $x^{-2}$ and $(x-1)^{-2}$ cancel since $(1-\alpha^2)/2=a-a^2/2$ and similarly for $b$. The remaining mixed coefficient is $ab-(1-\alpha^2-\beta^2+\gamma^2)/2=2st=J>0$. Every zero outside $[0,1]$ is strictly ascending. The vertex and infinity expansions give negative signs at both ends of $(-\infty,0)$ and positive signs at both ends of $(1,\infty)$, so neither interval contains a zero.

On $(0,1)$ put $H=x(1-x)\rho^2$ and $K=(2\alpha-1)/x-(2\beta-1)/(1-x)$. Then $H'/H=2V+K$. At a zero of $V$,
\[
 V'=\frac{H-2J}{2x(1-x)}.
\]
If also $V'=0$, then $V''=HK/(2x(1-x))$; if also $K=0$, then $V'''=HK'/(2x(1-x))$.

For $p=2$, $K>0$ and the vertex expansions give $V<0$ near both endpoints. A positive component bounded by zeros would require $H\ge2J$ at its left endpoint and $H\le2J$ at its right endpoint, whereas $H'>0$ throughout the component. This is impossible. A tangential zero has $V''>0$, also impossible since $V\le0$. Thus there are no regular critical points.

For $p\ge3$, $K$ increases strictly from $-\infty$ to $+\infty$ and has exactly one zero $x_*$. Now $V>0$ near zero and $V<0$ near one. A negative component bounded by zeros entirely to the left of $x_*$ is impossible: there $H$ would decrease, although at its left and right endpoints it must be respectively $\le2J$ and $\ge2J$. Similarly a positive component entirely to the right of $x_*$ is impossible. Any ascending crossing of $V=0$ therefore contradicts one of these two exclusions (use the component immediately before it on the left or immediately after it on the right). A degenerate zero left of $x_*$ has $V''<0$, producing an excluded negative component to its left; a degenerate zero right of $x_*$ has $V''>0$, producing an excluded positive component to its right. At $x_*$ a degenerate zero has $V''=0$, $V'''>0$, an ascending crossing. Thus every zero is simple and descending. There is exactly one, at $x_c$, where $W_{xx}<0<W_{yy}$ and $W_{xy}=0$ by reflection. It is a saddle of the amplitude.

The signs of $V$ along $(0,1)$ also give the required strict ordering of the amplitude values: the saddle amplitude is less than either vertex maximum when $p\ge3$, and the order-two vertex amplitude is less than the order-$q$ maximum when $p=2$.

\subsection{Lifting the critical points}
Locally away from $K_r$, after absorbing the phase of the section into the fiber coordinate, $f=A_*\cos\varphi$. A critical point occurs precisely when $dA_*=0$ and $\sin\varphi=0$. Its Hessian is congruent to the direct sum of $\cos\varphi\operatorname{Hess} A_*$ and $-A_*\cos\varphi$. This computation may be done in smooth uniformizing charts on the total space, which cover it locally by diffeomorphisms. Each maximum of the amplitude contributes minima and maxima; each saddle contributes index-one and index-two critical points. A regular fiber has $pq$ phase maxima and $pq$ phase minima, whereas $K_p$ has $q$ of each and $K_q$ has $p$ of each. The transverse simple zero along $K_r$ ensures that the real part has nonzero differential there.

For $p=2$ the maximum is on $K_q$ and the saddle on $K_p$, giving $(2,q,q,2)$. For $p\ge3$ the two exceptional maxima and the regular saddle give $(p+q,pq,pq,p+q)$. The strict amplitude inequalities established above prove ordering by index. All real nonzero combinations differ by a scale and a fiber rotation. In general the limiting eigenfunctions are not excellent, since each fiber can contain several distinct critical points with equal values.

\section{Nodal topology and selection by heat}\label{sec:heat}
The phase map $\Phi=\Psi/|\Psi|$ is a submersion on $M\setminus K_r$ by its nonzero vertical derivative. The simple transverse zero gives the local open-book model with binding $K_r$. Away from a small binding neighborhood, each page is a horizontal orbifold cover of the disk with cone orders $p,q$, of degree $pq$. It is connected: near the binding the phase has meridional degree one, so the page has one boundary circle; every page component must meet that boundary, since its projection is a covering of the connected punctured base. Thus
\[
\chi(F)=pq(1/p+1/q-1)=p+q-pq,\qquad g(F)=\tfrac12(p-1)(q-1).
\]
The circle action trivializes the phase map over each closed interval of phase length $\pi$: acting by $R_{\theta/(pq)}$ increases the phase by $\theta$. In a tubular neighborhood of the binding, the simple transverse zero gives ordinary polar coordinates for the phase, so the two endpoint pages meet smoothly along the binding in the real zero set. Each closed half-phase region is homeomorphic to $F\times[0,1]$ with the intervals over $\partial F$ collapsed (equivalently a thickening of the page with rounded boundary). It is a handlebody of genus $2g(F)$. In particular zero is a regular value and the surface is the horizontal splitting at $K_r$.

Sedgwick's irreducibility criteria \cite[Theorems 6.1 and 8.1]{Sedgwick} compare the exceptional multiplicity $r$ to the degree $d=\operatorname{lcm}(p,q)=pq$. For $r>pq$ the splitting is irreducible, and hence strongly irreducible by the weak-reducibility result of Schultens \cite{Schultens}, since the manifolds here are exceptional Seifert spaces with three cone points over the sphere. For $r<pq$, we have $d=pq>2$ and $g(F)>1$: the only pair with $g(F)=1$ is $(p,q)=(2,3)$, which in the hyperbolic range requires $r>pq$. Thus the splitting is not small by \cite[Lemma 5.2]{Sedgwick}. Theorem 6.1 of that paper gives reducibility, hence stabilization because the ambient Seifert manifold is irreducible. The standard vertical splitting has genus two; genus zero or one is impossible for a hyperbolic-base Brieskorn homology sphere, whose fundamental group surjects onto the infinite noncyclic triangle group. Thus the minimum Heegaard genus is two. To see the corresponding Morse lower bound, reorder the handles of any Morse function by index. The union of the zero- and one-handles is connected (the remaining handles cannot join components) and is a handlebody of genus $g=c_1-c_0+1$. Its complement is a handlebody of the same genus, so $c_2-c_3+1=g\ge g_H(M)$. The total number of critical points is therefore $2(c_0+c_3)+2g-2\ge2+2g_H(M)$. Conversely, a genus-$g_H(M)$ splitting gives a Morse function with signature $(1,g_H(M),g_H(M),1)$ by the handle construction. In our setting the minimum signature is $(1,2,2,1)$.

For $u_0\in L^2(M;\RR)$, let $\bar u_0$ be its average. On any closed Riemannian manifold the spectral theorem and smoothing of the heat semigroup imply
\[
 e^{\lambda_1t}(e^{t\Delta}u_0-\bar u_0)\longrightarrow P_{E_1}u_0\quad\text{in }C^j(M)\quad(j\ge0).
\]
Indeed after any fixed positive smoothing time the higher spectral tail decays at a rate controlled by the gap between the first two distinct positive eigenvalues. By Theorems~\ref{thm:analytic} and \ref{thm:finite}, the kernel of $P_{E_1}$ has real codimension two. Its complement is open and dense. The limiting function is a nonzero real part of $\Psi$, so $C^2$ stability of Morse functions and strict ordering, together with $C^1$ stability of a compact regular level, give the same critical-point signature, order by index and isotopy type of the mean level for all sufficiently large finite times. No assertion of excellence at finite times is made. Notice also that $c_1-c_0+1=c_2-c_3+1=(p-1)(q-1)$, as is required by the topology of the index-ordered Morse splitting. This agrees with the independent page-covering computation. In particular the mean level, rather than the uncentered zero level of a general initial datum, is the relevant surface.

\begin{center}
\begin{tabular}{lrrll}\toprule
Triple & Candidate eigenvalue & Nodal genus & Signature & Nodal type\\\midrule
$(2,3,7)$ & $42$ & 2 & $(2,3,3,2)$ & Strongly irreducible\\
$(3,4,11)$ & $660/1849$ & 6 & $(7,12,12,7)$ & Stabilized\\
$(2,5,59)$ & $1770/27889$ & 4 & $(2,5,5,2)$ & Strongly irreducible\\
$(2,q,4q-1)$ & $h+h^2$ & $q-1$ & $(2,q,q,2)$ & Strongly irreducible\\\bottomrule
\end{tabular}
\end{center}
The entries describe first eigenfunctions; the first three examples use the finite-range theorem for their spectral rank. For $q\ge51$ odd, $r\ge203$, so the analytic theorem alone proves Corollary~\ref{cor:unbounded}.

\section{Finite-range verification}\label{sec:finite}
We now prove Theorem~\ref{thm:finite}. The proof consists of a finite coverage calculation followed by strictly certified lower bounds for the remaining sectors. The input data are rational certificates, not floating-point approximations to eigenfunctions. The supplementary archive contains the verification implementation, all certificate data, and the commands needed to check coverage and each remaining inequality. The coverage calculation and rational disk checks use exact integer/rational arithmetic. The final three magnetic cases are certified by polynomial matrix inequalities, with outward-rounded integer intervals; no finite-element eigenvalue bound is used. The full verification, including coverage, disk, scalar and matrix polynomial checks, was rerun for the present revision; its output accompanies the certificate data. The analytic implications of these computations are given below.

For $r<200$, the first screening algorithm groups the weights $1\le m<pq$ by divisibility by none or by exactly one of $p,q,r$. Their cardinalities are $pq-1-\sum_a\lfloor(pq-1)/a\rfloor$ and $\lfloor(pq-1)/a\rfloor$. For an excluded pattern, the lower bound $1/X$ and \eqref{eq:mass} exclude every member. The second algorithm uses exact angular characters and \eqref{eq:local} for each remaining weight. In both stages cone geometry is certified with rational trigonometric bounds. The coverage code uses the weaker scalar lower bound $1/4+5h$ from Lemma~\ref{lem:poincare}, so that its rational upper variance bound at a given horizontal-energy threshold $E$ is $4E/(1+20h)$. For example, if $\theta,v,z$ are respectively a lower bound for the area fraction and upper bounds for the variance and $E_0/c$, the exclusion follows from
\[
\sqrt{\theta(1-v)}>\sqrt{(1-\theta)v}+\sqrt z.
\]
It is verified by $A-B-C>0$ and $(A-B-C)^2>4BC$ for $A=\theta(1-v)$, $B=(1-\theta)v$, $C=z$. No floating-point search is needed in the verification.

\begin{center}
\begin{tabular}{lr}\toprule
Hyperbolic coprime triples & $372759$\\
Positive weights below $pq$ & $2310995258$\\
Weights after grouped screening & $93420$\\
Weights after individual screening & $336$\\
Additional rational disk certificates & $328$\\
Special weights & $8$\\\bottomrule
\end{tabular}
\end{center}
The 328 rational certificates use the quadratic auxiliary functions and inequality \eqref{eq:global}. The verifier also checks 23 supplementary Barta polynomials and one Casimir transfer. For a transfer from $0<m<D$ to weight $m-D$ followed by conjugation, absence of holomorphic sections ensures nonzero descent, and the horizontal-energy threshold becomes $h+h^2-2(m/D)^2+((D-m)/D)^2$ by \eqref{eq:casimir}. With the improved scalar bounds below, the smallest strict exclusion margin in the rational checks is at least $169099/10^8$. The disk verifier now computes the new scalar bounds directly, with no scalar finite-element premise. One disk certificate, weight 4 at $(2,5,7)$, uses this improvement.

\subsection{A two-nodal-domain refinement of the scalar gap}\label{sec:scalarrefine}
The two scalar exceptions can be treated without finite elements. Write $A_B=2\pi\delta$, $h=1/(r\delta)$ and $H=1/(q\delta)$, and let $u$ be a real first nonconstant scalar eigenfunction. Its positive and negative nodal domains are connected by Courant's theorem, which applies to the orbifold Laplacian (equivalently the invariant elliptic problem in the uniformizing charts). After changing sign, the positive domain excludes the vertex of order $r$. For a regular $t>0$, the complement of $\{u>t\}$ is connected: every component must meet $\{u\le0\}$, since otherwise it has an interior positive minimum, contradicting $\Delta u=-\Lambda_B u$. The set $\{u\le0\}$ is connected, being the closure of the negative nodal domain; the local strong maximum principle implies that every zero is approached by negative values. Hence each component of $\{u>t\}$ is a topological disk on the sphere. These arguments hold also at a cone point by lifting to its smooth chart.

Let $s$ denote the area of such a superlevel. If every component disk contains at most one cone point, its perimeter is bounded below by $\sqrt{s_i^2+4\pi s_i/q}$, with $s_i$ its area, by the lifted-disk argument of Lemma~\ref{lem:iso}. Summing gives the same bound with $s$ in place of $s_i$. Otherwise, a component contains the two vertices of orders $p,q$. Its complementary disk contains only the vertex of order $r$, and has area at least $A_B-s$. In either case,
\[
 |\partial\{u>t\}|^2\ge\min\{s^2+4\pi s/q,\,(A_B-s)^2+4\pi(A_B-s)/r\}.
\]
This assertion is only for the specified superlevels, not arbitrary subsets avoiding the largest cone. For the other nodal domain the original bound of Lemma~\ref{lem:iso} applies when the area of the superlevel is at most $A_B/2$.

Define $P_{h,H}(y)=\min\{y^2+2Hy,(1-y)^2+2h(1-y)\}$. Given $S\in(1/2,1)$, the area of the positive domain is either at most $S A_B$, or the other domain has area less than $(1-S)A_B$. By coarea and decreasing rearrangement with $y=s/A_B$, extending the rearranged function by zero to the endpoint if necessary, we obtain
\begin{equation}\label{eq:twodomains}
\Lambda_B\ge\min\{\nu(P_{h,H},S),\nu(P_{h,h},1-S)\},\qquad
\nu(P,b)=\inf_{v(b)=0}\frac{\int_0^b P|v'|^2\,dy}{\int_0^b |v|^2\,dy}.
\end{equation}
In the second term only the increasing quadratic branch is used, since $1-S<1/2$.

Here are short exact polynomial certificates for the one-dimensional bounds. The branches of $P_{h,H}$ meet at $c=(1+2h)/(2+2h+2H)$. For a rational trial value $\ell$, take the degree-$N$ polynomial $a(y)=\sum_{j=0}^N a_jy^j$ defined by
\[
a_0=1,\qquad a_{j+1}=-\frac{j(j+1)+\ell}{2H(j+1)^2}a_j.
\]
On the second branch, if required, set $x=y-c$, $P_{h,H}=P_0+P_1x+x^2$, and use $b(x)=\sum_{j=0}^N b_jx^j$ with $b_0=a(c)$, $b_1=a'(c)$ and
\[
b_{j+2}=-\frac{(j+1)^2P_1b_{j+1}+(j(j+1)+\ell)b_j}{P_0(j+1)(j+2)}.
\]
The resulting test function $\phi$ and its flux $P\phi'$ are continuous at the interface. On each interval it suffices to check positivity of $\phi$ and of $-(P\phi')'-\lambda\phi$. The positive-function transform then proves $\nu(P,b)\ge\lambda$ (the endpoint term at zero vanishes since $P(0)=0$, and the other endpoint is Dirichlet). The strict residual in these certificates also gives strict inequality. The same recurrence with $H=h$ applies to the second term of \eqref{eq:twodomains}. Positivity follows by checking the Bernstein coefficients on each of the intervals, using rational arithmetic only. The following inputs suffice; the last line is an additional scalar estimate not needed to exclude the three remaining magnetic weights.
\begin{center}
\small
\begin{tabular}{lrrrrrr}\toprule
$(p,q,r)$ & $h$ & $H$ & $S$ & $\ell$ & $N$ & $\lambda$\\\midrule
$(2,3,7)$ & $6$ & $14$ & $59/100$ & $43$ & $8$ & $85/2$\\
$(2,5,7)$ & $10/11$ & $14/11$ & $113/200$ & $67/10$ & $7$ & $133/20$\\
$(3,4,5)$ & $12/13$ & $15/13$ & $547/1000$ & $133/20$ & $7$ & $33/5$\\\bottomrule
\end{tabular}
\end{center}
All Bernstein coefficients of the test functions and residuals on their respective intervals are strictly positive, as verified by the rational script \texttt{verify\_scalar.py}. The table and recurrences completely specify these small certificates, independently of any mesh or eigenvalue approximation.

For $(2,3,7)$, $D=1$, $h=6$, and weights $1,\ldots,5$ have negative desingularized degrees. Nonzero successive descents to weight zero express their eigenvalues as $\mu+2m^2$ with $\mu>0$ a scalar eigenvalue of $B$. The new lower bound $\Lambda_B>85/2>42$ excludes the basic sector and all five competing weights. For $(2,5,7)$ the new bound $\Lambda_B>133/20$ is sufficient for the rational disk certificate at weight 4. Thus neither scalar problem requires a matrix computation.

\subsection{Remaining magnetic exceptions}
For $(3,4,5)$, the remaining weights are $m=3,4,5$, with characters $(0,1,4)$, $(2,0,2)$, $(1,3,0)$ respectively. Reflection of the doubled triangle combined with conjugation identifies the line bundle and connection with themselves. Here is the global justification. If $\sigma$ is reflection across the triangle boundary, the pullback conjugate line bundle $\sigma^*\overline{\mathcal L_m}$ has the same unitary curvature as $\mathcal L_m$ because $\sigma^*\omega_B=-\omega_B$. Their tensor quotient has flat connection and hence is trivial by the triangle-group character argument of Lemma~\ref{lem:weightshift}. A parallel unitary identification produces an antiunitary lift of $\sigma$. Its square is a parallel scalar, equal to one at any regular fixed base point because every antiunitary map of a one-dimensional complex Hermitian space squares to the identity. An eigenfunction can therefore be chosen fixed by this lift. On the triangle its trace lies on a real line in the complex fiber along each side. This fixed real line is parallel along the side, because the lift preserves the connection. In a gauge $d-ikA$, its angle modulo $\pi$ therefore has derivative $kA(\dot\gamma)$ along an oriented side $\gamma$. In radial gauge from the vertex of trivial character the two incident lines are constant and can be taken equal to $\RR$. On the third side the radial gauge $A=(\cosh s-1)d\varphi$ has a constant sign on the oriented tangent (the opposite geodesic crosses the radial rays in their angular order). Stokes' theorem, using $A=0$ on the two radial sides, gives total angle variation of magnitude $k\operatorname{area}(T)=m\pi/60$. The angle between the fixed lines at a cone point of order $a$ is $j_a\pi/a$ modulo $\pi$ up to sign: the product of the two reflected antiunitary lifts is the local rotation with character $\exp(2\pi i j_a/a)$, and the product of two conjugations in lines at angles $\theta_1,\theta_2$ multiplies by $\exp(2i(\theta_1-\theta_2))$. Thus the endpoint acute angles to $\RR$ are $(\pi/4,\pi/5)$, $(\pi/3,2\pi/5)$ and $(\pi/3,\pi/4)$, respectively, by the local characters. Their differences equal the total variation. In each case this variation is less than the sum of the endpoint acute angles and less than the length of the alternate path through $\pi/2$. Consequently, the folded acute angle stays between its two endpoint values; it cannot pass through either $0$ or $\pi/2$. More explicitly, let $\vartheta_0$ be the smaller acute endpoint angle in each case. First fold the two components into the closed first quadrant by taking their absolute values. Then replace the polar angle $\vartheta\in[0,\pi/2]$ by $\min(\vartheta,\vartheta_0)$, keeping the radial coordinate unchanged. Both maps are norm-preserving and $1$-Lipschitz: for the second map this follows from the polar expression for squared Euclidean distance and the fact that angle differences do not increase. Their composition maps $H^1$ functions to $H^1$ functions without increasing ordinary Dirichlet energy. It fixes the trace condition on the two incident sides and maps the trace on the third side to a constant line at angle $\vartheta_0$. This proves the required lower comparison of ordinary Rayleigh quotients. If $\nu_m$ denotes the lowest ordinary vector-valued eigenvalue with these traces, then
\[
\inf\Spec H_{m/13}\ge\big(\sqrt{\nu_m}-(m/13)\|A\|_\infty\big)^2
\]
when the difference is positive. The radial gauge gives $\|A\|_\infty\le\tanh(R_{\max}/2)$, where $R_{\max}$ is the maximum distance from the trivial-character vertex to the two other vertices. This bounds the distance throughout the triangle by geodesic convexity of hyperbolic balls. The $L^2$ triangle inequality for the covariant derivative is used before squaring, so the positivity of the difference is essential. For the polynomial comparison below we further decrease the constant trace angle to a rational slope: write the line on the opposite side as $\operatorname{span}(1,t_m)$ with
\[
 t_3=363/500,\qquad t_4=433/250,\qquad t_5=1.
\]
These slopes are positive and no greater than the tangents of the respective acute angles $\pi/5,\pi/3,\pi/4$. A second angular clipping, of exactly the same kind, proves that the infimum for these new line constraints is a lower bound for $\nu_m$. The trigonometric comparisons for the rational slopes are included in the certificate verifier.

\subsection{A matrix Barta inequality and its polynomial certificates}\label{sec:vectorbarta}
We now bound this ordinary vector Rayleigh quotient without approximating the spectrum. The following integration-by-parts inequality is useful for vector-valued functions with linear trace constraints. Its scalar specialization is the vector-field form of Barta's inequality of Bessa and Montenegro \cite{BM}; matrix comparison identities have antecedents in the Picone theory for elliptic systems \cite{Kreith}. We use this familiar completion-of-squares mechanism with edge-dependent trace lines and give explicit polynomial positivity certificates for the three particular triangle problems. No priority claim for the general matrix identity is needed.
\begin{lemma}[Matrix completion of squares]\label{lem:matrixbarta}
Let $T$ be a compact Riemannian triangle, and let $u\in H^1(T;\RR^2)$ have trace in a prescribed real line $L_e$ on each edge $e$. Let $F=\sum_i F^i\partial_i$ be a smooth contravariant vector field with values in symmetric real $2\times2$ matrices. If
\[
 \operatorname{div}_g F-\sum_{i,j}g_{ij}F^i F^j\succeq \lambda I_2,
 \qquad \langle F_\nu v,v\rangle\le0\quad(v\in L_e),
\]
where $\succeq$ is the positive-semidefinite order and $F_\nu=g(F,\nu)$ uses the outward unit normal, then $\int_T|du|_g^2\ge\lambda\int_T|u|^2$.
\end{lemma}
\begin{proof}
In the trivial Euclidean target bundle, expand the square of the vector-valued one-form $du+F^\flat u$, where $F^\flat$ is obtained by lowering the spatial index with $g$. Symmetry of the matrix entries yields
\begin{align*}
\int_T|du|_g^2={}&\int_T|du+F^\flat u|_g^2\\
 &+\int_T\left\langle\left(\operatorname{div}_gF-\sum_{i,j}g_{ij}F^iF^j\right)u,u\right\rangle
 -\int_{\partial T}\langle F_\nu u,u\rangle.
\end{align*}
The formula holds for $H^1$ functions by the trace theorem and integration by parts applied to the products of their components. The assumptions make the first and last terms nonnegative and give the asserted bound.
\end{proof}

For reproducibility we describe the exact coordinates and polynomial tests. Label the vertices of $T$ by their orders $3,4,5$ and denote them by $0,1,2$. In the hyperboloid model take future unit timelike representatives $P_i$, with Lorentz form $\langle P_i,P_j\rangle_L=-H_{ij}$. Thus $H_{ii}=1$ and the hyperbolic cosine rule gives
\[
 H_{ij}=\frac{c_k+c_i c_j}{s_i s_j},\qquad
 c_i=\cos(\pi/a_i),\quad s_i=\sin(\pi/a_i),\quad (a_0,a_1,a_2)=(3,4,5),
\]
for $\{i,j,k\}=\{0,1,2\}$. Choose the time axis along $P_0+P_1+P_2$. Set $d_i=\sum_j H_{ij}/(\sum_{i,j}H_{ij})^{1/2}$; the Klein projections $w_i\in\RR^2$ then satisfy $w_i\cdot w_j=U_{ij}:=1-H_{ij}/(d_id_j)$. Let $J$ have columns $w_1-w_0,w_2-w_0$. With $G=J^TJ$ and $b=J^Tw_0$, one has
\[
 G_{ij}=U_{ij}-U_{i0}-U_{0j}+U_{00},\quad b_i=U_{0i}-U_{00}\quad(i,j=1,2).
\]
The reference simplex is $\xi=(x,y)$, $x,y\ge0$, $x+y\le1$, with $w=Jv$, $v=\xi+G^{-1}b$. Put $a=1-v^TGv>0$ and $\ell=Gv$. In these coordinates the hyperbolic metric and its density are
\[
 g_{ij}=\frac{G_{ij}}a+\frac{\ell_i\ell_j}{a^2},\qquad
 \sqrt{\det g}=|\det J|a^{-3/2}.
\]

Use two symmetric matrix polynomials $B^1,B^2$ and take $F^i=aB^i$. The matrix on the left of the interior inequality in Lemma~\ref{lem:matrixbarta} becomes the polynomial matrix
\begin{equation}\label{eq:matrixresidual}
 \mathcal Q=a\sum_i\partial_i B^i+\sum_i\ell_i B^i
 -\sum_{i,j}(aG_{ij}+\ell_i\ell_j)B^iB^j.
\end{equation}
It is symmetric, since the spatial coefficients are symmetric. For an edge with outward reference conormal $n=(1,1),(-1,0)$ or $(0,-1)$ and trace direction $L=\operatorname{span}(1,t)$, it suffices to impose the polynomial identity
\begin{equation}\label{eq:matrixboundary}
 (1,t)\left(\sum_i n_i B^i\right)(1,t)^T=0
\end{equation}
on that edge. Indeed $F_\nu$ is a positive multiple of this conormal contraction of $F$.

The certificate data in \texttt{fields.json} are rational coefficients of $B^i$ in the triangular Bernstein basis
\[
 \beta_{abc}^{(d)}(x,y)=\frac{d!}{a!b!c!}x^ay^b(1-x-y)^c,\qquad a+b+c=d.
\]
Here the three independent matrix entries are ordered $11,12,22$. The stored coefficient order is increasing $a$, then increasing $b$ (with $c=d-a-b$). The two sides incident to the trivial-character vertex have $t=0$, the opposite side has $t=t_m$. Equation~\eqref{eq:matrixboundary} is verified by exact rational arithmetic on the edge Bernstein coefficients. The interior test is independent of the numerical optimization used to find the fields. The verifier constructs the Bernstein coefficients of $\mathcal Q-\lambda I_2$ using polynomial multiplication, differentiation and degree elevation. All geometric constants and all subsequent operations are enclosed in intervals with integer endpoints scaled by $10^{100}$; square roots use integer square roots, and trigonometric constants use alternating Taylor bounds with Machin's formula for $\pi$. For a symmetric coefficient matrix with diagonal lower endpoints $d_1,d_2$ and off-diagonal interval $[l,u]$, the verifier checks
\[
 d_1>0,\qquad d_2>0,\qquad d_1d_2>\max(l^2,u^2).
\]
Positivity of every coefficient implies pointwise positivity because the Bernstein basis is nonnegative and sums to one. When this sufficient test fails, bisect the reference subtriangle along a longest edge and restrict the coefficient matrices by de Casteljau averaging at the midpoint. This is a polynomial positivity test on the entire domain, not a check at sampled points. The verifier terminates with the following strictly positive certificates.
\begin{table}[htbp]
\centering\small
\begin{tabular}{rrrrrr}\toprule
$m$ & Field degree & $\lambda$ & Tested triangles & Depth & Residual degree\\\midrule
3 & 5 & $9/4$ & 85 & 8 & 12\\
4 & 5 & $5/2$ & 29 & 5 & 12\\
5 & 9 & $47/20$ & 69 & 8 & 20\\\bottomrule
\end{tabular}
\caption{Matrix polynomial positivity certificates for the ordinary trace problems. Counts include subdivided triangles.}\label{tab:vectorcert}
\end{table}

Lemma~\ref{lem:matrixbarta} gives the indicated lower bounds on $\nu_m$. The radial-gauge magnetic correction, with the same interval geometry, yields the following strictly certified rational bounds (not rounded numerical eigenvalues):
\begin{center}
\begin{tabular}{rrr}\toprule
$m$ & Horizontal magnetic lower bound & Required threshold\\\midrule
3 & $184765/100000$ & $291/169$\\
4 & $189544/100000$ & $284/169$\\
5 & $163196/100000$ & $275/169$\\\bottomrule
\end{tabular}
\end{center}
The verifier checks that the square-root differences are positive before squaring and that each resulting bound strictly exceeds both its displayed rational lower bound and the required threshold. Thus all three remaining weights are excluded. Together with the coverage, scalar bounds and disk certificates, this completes the proof of Theorem~\ref{thm:finite}. No finite-element comparison, interpolation constant or numerical eigenvalue approximation is a premise of the proof.

\section{Discussion}
The analytic part of the proof gives a mechanism for the selection of complicated topology by a simple local flow. The Seifert fibration governs the magnetic sectors, the hyperbolic orbifold geometry determines the amplitude, and the phase map provides the horizontal open book. Spectral minimization selects the least expensive Fourier sector, not necessarily the smallest number of Morse critical points or the smallest Heegaard genus. This is a counterpoint to a universal ``heat selects minimal topology'' principle even within a fixed Thurston model geometry.

Several further questions remain. One is to find an entirely analytic spectral comparison that also covers the finite range. Another is to determine the dependence on a vertical metric parameter $\tau$ in $g_\tau=\pi^*g_B+\tau^2\eta^2$, for which the sector operator becomes $H_k+k^2/\tau^2$. The competition between weights can change with $\tau$, and a classification of all transition regimes is not asserted here. A third question is whether higher heat layers generically separate repeated critical values of the limiting eigenfunction. None of these extensions is needed for Corollary~\ref{cor:unbounded}.

\appendix
\section{Reproducibility of the computer-assisted proof}
The supplementary archive includes the certificate inputs, the verification implementation and execution logs. The verifier requires Python 3 (standard library only) and a C++17 compiler supporting \texttt{\_\_int128} and UBSan. Run \texttt{python verificar\_auditoria.py} from the directory \texttt{auditoria\_independiente/}. The stages regenerate rational cosine bounds, check all grouped and individual exclusions, verify the three matrix polynomial inequalities, and check the remaining disk certificates, including the one-dimensional scalar polynomial bounds. The stages may also be run separately; see the supplement's README. Assertions must remain enabled. The matrix verifier \texttt{verify\_vector.py} reads the rational data in \texttt{fields.json} and uses \texttt{geometry\_interval.py} for outward interval operations. The decisive comparisons use rational or integer arithmetic; decimal output is for readability only. No numerical optimizer is needed to reproduce the proof.

For completeness, the Bernstein coefficient of degree $n\ge d$ of a polynomial $\sum_{j=0}^d a_jx^j$ is $\sum_{j=0}^i a_j\binom ij/\binom nj$. Nonnegative coefficients imply nonnegativity on $[0,1]$. Each disk certificate validates its radius geometry, angular character, local energy estimate, and the strict inequality \eqref{eq:global}. The scalar bounds in Section~\ref{sec:scalarrefine} enter the base-sector proof and the disk comparison at $(2,5,7)$; their verification uses only the displayed recurrences and rational Bernstein tests. Earlier finite-element calculations are not part of the present proof and are not needed to reproduce it. The verification is finite and deterministic; no claim relies on a sampled spectrum. The matrix subdivision chooses edges using dyadic coordinates solely to control the subdivision order: any edge choice yields an exact partition by the Bernstein midpoint identities, and no floating-point geometric comparison enters the positivity test.

\section*{Data and code availability}
The supplementary archive contains all active verification code, certificate data and the complete output of the finite-range verification. The analytic range and the unbounded-genus corollary do not require these computations. The supplementary archive is publicly available on Zenodo \cite{CVcert} at DOI: \href{https://doi.org/10.5281/zenodo.24957702}{10.5281/zenodo.24957702}.

\section*{Funding}
This research was funded by Universidad EAFIT (Colombia), project ``Study and Applications of Diffusion Processes of importance in Health and Computation'' (project code 11740052022).

\section*{Declaration of AI assistance}
OpenAI's ChatGPT was used during the preparation of this work for mathematical exploration, developing and revising proof arguments, generating and revising verification code, checking computations, literature searches, and drafting and editing the manuscript. The computer-assisted part of the proof is supplied as explicit certificate data and deterministic verification programs; it does not require access to an AI system.

\end{document}